\documentclass[reqno]{amsart}
\usepackage[a4paper,left=2.7cm,right=2.7cm,top=3.1cm,bottom=2.9cm]{geometry}
\usepackage{amsmath,amssymb,amsthm}
\usepackage{mathrsfs}
\usepackage{tikz-cd}
\usepackage[pdftitle={Manin--Mumford for Anderson  modules},colorlinks=true,linkcolor=black,citecolor=blue,urlcolor=black]{hyperref}
\newtheorem{thm}{Theorem}

\newcommand{\restatedname}{}
\newtheorem*{restated}{\restatedname}
\newenvironment{restatethm}[2]
  {\renewcommand{\restatedname}{Theorem~\ref{#1}}\begin{restated}[#2]}
  {\end{restated}}
\newtheorem{lem}{Lemma}[section]
\newtheorem{theorem}[lem]{Theorem}
\newtheorem{proposition}[lem]{Proposition}
\newtheorem{cor}[lem]{Corollary}
\theoremstyle{remark}
\newtheorem{remark}[lem]{Remark}
\newcommand{\A}{\mathscr{A}}
\newcommand{\C}{\mathbb{C}_\infty}
\newcommand{\F}{\mathbb F}
\newcommand{\Ga}{\mathbb G_a}
\newcommand{\Zar}[1]{\overline{#1}^{\,\mathrm{Zar}}}
\newcommand{\norm}[1]{\lVert#1\rVert}
\newcommand{\proofstep}[1]{%
  \medskip
  \noindent\emph{#1.}
}
\DeclareMathOperator{\Lie}{Lie}
\DeclareMathOperator{\Stab}{Stab}

\title{Manin--Mumford for Anderson modules}

\author{Francesco Maria Saettone}
\address{Department of Mathematics, Weizmann Institute of Science, Rehovot, Israel}
\email{francesco.saettone@weizmann.ac.il}



\begin{document}
\begin{abstract}
We  establish the analog of the Manin--Mumford conjecture for  Anderson modules via the Pila--Zannier strategy:  we prove an Ax--Lindemann theorem for the Anderson exponential and a polynomial lower bound for the size of Galois orbits of torsion points. The rigid analytic Pila--Wilkie theorem of Binyamini and Kato supplies the counting estimate.
\end{abstract}
\maketitle
\vspace{-1.5\baselineskip}

	\tableofcontents
\section{Introduction}

\noindent\textbf{Manin--Mumford and the Pila--Zannier strategy.}\quad
Let $A$ be a complex abelian variety. The Manin--Mumford
conjecture, proved by Raynaud  \cite{raynaud-curves,raynaud},
asserts that torsion points can be Zariski dense in an irreducible
closed subvariety $X\subset A$ only for a ``special" reason, i.e., $X$ is the translate of an abelian subvariety by a torsion point.

Twenty five years later Pila and Zannier \cite{pz} gave an entirely
new proof of Manin--Mumford. Their method has since become a
standard approach to problems of unlikely intersections
(see, for instance, \cite{zannier}). Its idea is
to count the Galois conjugates of a single torsion point in two
different ways. A theorem of Masser \cite{masser} gives a lower bound
for their number, which grows like a power of the order of the point.
The counting theorem of Pila and Wilkie \cite{pw-original} gives an
upper bound, which grows more slowly than any power, but only for
conjugates lying off the positive dimensional cosets contained in $X$, and a torsion point of large order must therefore lie on such a coset.
For a detailed account of the Pila--Zannier proof over number
fields, we refer to the classical survey \cite[\S5.1]{scanlon-survey}.

Later Pila \cite{pilaAO} brought the same strategy to  the Andr\'e--Oort conjecture, giving the first unconditional proof of the conjecture for arbitrary
products of modular curves, and the same
strategy has since yielded the Andr\'e--Oort conjecture for all
Shimura varieties \cite{pst}; see the nice survey \cite{tsimerman}
for an account of this beautiful story.

\medskip
\noindent\textbf{The function field setting.}\quad
In joint work with Gal Binyamini and Dmitry Novikov \cite{bns}, we
developed a rigid analytic form of the Pila--Zannier strategy over
function fields of positive characteristic. No $o$-minimal structure
is available in this setting, and a crucial point of \cite{bns} is
that the strategy can nevertheless be carried out. Its counting step,
there as here, rests on the rigid analytic Pila--Wilkie theorem of
Binyamini and Kato \cite{bk}. Combined with Ax--Lindemann theorems for
the Drinfeld exponential, this gave
by a single method Manin--Mumford for a product of two Drinfeld
modules of equal rank.

The present paper carries the strategy much further. Over function
fields, Anderson modules, introduced in \cite{anderson}, generalize Drinfeld modules to higher
dimension, and the abelian uniformizable ones can be thought of as 
analogs of complex abelian varieties. Denis in 1992 \cite{den-ml} conjectured an analog of the Manin--Mumford theorems in this setting, with
subgroups stable under all multiplications in the role of abelian
subvarieties. Scanlon \cite{scanlon} proved the torsion case for
powers of a single Drinfeld module, exploiting model theory. Rather surprisingly, it was then showed in \cite{dem}  that the torsion case of Denis's conjecture fails in general, and a corrected form
of the conjecture was proposed in \cite{dem}. The interesting counterexamples there reveal two phenomena with no counterpart for abelian varieties.
\\
The first arises in products of Drinfeld modules of different ranks,
which must be excluded, as also observed in \cite[Example~3.5]{bns}.
The right hypothesis is \emph{purity}. As explained in \cite{bh-pure}, pure uniformizable Anderson modules are rather faithful analogs of
abelian varieties: each has a weight
and nonzero morphisms exist only between objects of the same
weight. A Drinfeld module of rank $r$ is pure of weight $1/r$, so a
product of Drinfeld modules of different ranks is not pure. 
\\
The second phenomenon survives purity. On an abelian variety,
multiplication by an integer $n$ acts on the tangent space as the
scalar $n$, so every algebraic subgroup is stable under all
multiplications. On an Anderson module, an element $a$ of the
coefficient ring acts on the tangent space as $a$ plus a nilpotent
matrix: an algebraic subgroup can thus be stable under some
multiplications but not under others, and still contain a Zariski
dense set of torsion points (see \cite[Proposition~2.5]{dem}). 

\medskip
\noindent\textbf{Main results.}\quad
We prove the Manin--Mumford conjecture for pure uniformizable abelian
Anderson modules of arbitrary dimension, as correctly formulated in \cite{dem}. The special subvarieties turn
out to be the translates by torsion points of subgroups stable under
a single, explicit ring of multiplications: the elements of the
coefficient ring that act on the tangent space as scalars.

Let us recall some standard notation. Let $C$ be a smooth, projective, geometrically connected curve over
$\F_q$, with function field $K$. Fix a closed point $\infty\in C$ and set
$A:=\text{H}^0(C-\{\infty\},\mathcal O_C)$.
We denote by $K_\infty$ the completion of $K$ at $\infty$ and by
$\C$ the (algebraically closed) completion of an algebraic closure of $K_\infty$.

Let $\A=(\Ga^m,\Phi)$ be a pure uniformizable abelian Anderson
$A$-module over $\C$, with exponential $\exp \colon \Lie \A\rightarrow \A(\C)$, and let $p$ be the characteristic of $\C$. Consider  the ring of
\emph{scalar multiplications}
$A_0=\{a\in A:d\Phi_a=aI\}$;
we shall call a reduced connected algebraic
subgroup of $\A$ stable under $\Phi(A_0)$ a \emph{sub-$A_0$-module}.

\begin{thm}\label{mm}
Let $X\subset \A$ be an irreducible closed algebraic subvariety
containing a Zariski dense set of torsion points. Then $X$ is the
translate of a sub-$A_0$-module by a torsion point.
\end{thm}

For $A=\F_q[T]$, Theorem~\ref{mm} proves the torsion case of Denis'
conjecture \cite{den-ml}, in the corrected form due to Demangos
\cite[Conjecture~2.18]{dem}. Indeed, as the leading coefficient of $\Phi_{T^i}$ is invertible
for some $i>0$, we get that $\A$ is pure and abelian, see \cite[\S4.5, after (4.5.2)]{np}. For Drinfeld modules $A_0=A$, so the
theorem applies to products of arbitrarily many, possibly distinct,
Drinfeld modules of the same rank.

Following the Pila--Zannier strategy, Theorem~\ref{mm} indeed follows from the rigid analytic Pila--Wilkie theorem
together with two results of independent interest: a functional
transcendence theorem for the exponential, and a lower bound for the
Galois orbits of torsion points.

\begin{thm}[Ax--Lindemann]\label{main}
Let $X\subset \A$ be a closed algebraic subvariety and let $W$
be a maximal irreducible algebraic subvariety of $\exp^{-1}(X)$.
Then $\exp(W)$ is a translate of a sub-$A_0$-module of $\A$.
\end{thm}

For a torsion point $P$ of $\A$, let $AP$ denote the cyclic
$A$-module generated by $P$ and let us set
\[
    N(P):=\#(AP)=\#(A/\operatorname{Ann}_A(P)).
\]

\begin{thm}[Large Galois orbits]\label{orbits}
Let $M\subset\C$ be a finitely generated extension of $K$ over which
$\A$ is defined. For every torsion point $P$ of $\A$,
\[
        \#\bigl(\operatorname{Gal}(M^{\rm sep}/M)\cdot P\bigr)
        \gg_{\A,M} N(P)^{1/(4m)}.
\]
\end{thm}

\medskip
\noindent\textbf{Comparison with the classical strategy.}\quad
Classically, period coordinates identify torsion with the rational
points of $[0,1)^{2g}$, where $g$ is the dimension of the abelian
variety. Here we fix a nonconstant $S\in A_0$ and a basis
$\lambda_1,\ldots,\lambda_r$ of the period lattice over $B=\F_q[S]$.
We  count rational points in period coordinates via
\[
\ell\colon \C^r\rightarrow\Lie \A,\qquad
(v_1,\ldots,v_r)\mapsto\sum_{i=1}^r v_i\lambda_i .
\]
A torsion point of $B$-order $b$ has a unique representative
$v=(c_1/b,\ldots,c_r/b)$ under $\exp\circ\ell$ with $c_i\in B$ and
$\deg c_i<\deg b$. We can thus count in the unit polydisk. As observed
in \cite{bns}, if $r>m$, the inverse image of $X$ under $\exp\circ\ell$
is a union of positive dimensional affine fibers of $\ell$. Its
transcendental part is empty, but each fiber contains, by independence of the periods, at most one
$\F_q(S)$-rational point. We therefore
use the refinement in {\em blocks} of the counting theorem, which  covers the
tuples of height at most $H$ by $O_\varepsilon(H^\varepsilon)$ algebraic blocks.
Those on which $\ell$ is constant contribute at most one point each.
By Theorem~\ref{main} the others map into positive dimensional
submodule translates contained in $X$.

We show that the union $D_X$ of all such translates in $X$ is
closed. Choose a finitely generated field $M/K$ over which
$\A,X$ and $D_X$ are defined. If $P\in X-D_X$ is torsion,
the reduced period coordinates of each conjugate have height at most
$\#(BP)\le N(P)$. The two counts now give
\[
    N(P)^{1/(4m)}\ll_{\A,M}[M(P):M]
    \ll_{\A,X,\varepsilon} N(P)^\varepsilon.
\]
Taking $\varepsilon<1/(4m)$ leaves only finitely many such $P$.

Purity is essential in Theorem~\ref{main}. For $m=2$, the curve
$y=x^q$ spans $\Lie \A$, so its exponential image is Zariski dense.
For the Drinfeld lattices $\Lambda=\F_q[T^{1/q}]$ and $\Lambda'=\F_q[T]$
of ranks $q$ and $1$, the product expansion of the Drinfeld exponential gives $\exp_\Lambda(x)^q=\exp_{\Lambda'}(x^q)$, so that product exponential then
carries this curve onto itself, as noticed in \cite[Example~3.5]{bns}.

Our proof of Ax--Lindemann extends and  generalizes the argument of
\cite[Section~3.1]{bns} for a product of two Drinfeld modules. There, a rather simple-minded monodromy argument
shows that, up to translation, $W$ is the zero locus of
an additive polynomial. Comparing the growth of the two period lattices, we then showed that $W$ is a line.

Both steps require some work in higher dimension.
For the first, consider $Y=\Zar{\exp(W)}$. Using the Hasse--Schmidt foliation argument of \cite{bns-as}, we show
that the general fiber of the Zariski closure of the graph of $\exp|_W$ is contained in a coset of $\Stab(Y)$.
Thus, for every additive equation $P$ of $\Stab(Y)$,
the function $P\circ\exp$ is algebraic on a general curve
in $W$.

For the second,  a new difficulty arises: a line in $\Lie\A$ may contain no nonzero periods. We therefore
replace the counting argument of \cite[Proposition~3.4]{bns}
by a growth argument. Purity provides a uniform growth
estimate for the exponential which, combined with the
algebraicity established above, allows us to conclude
that $Y$ is a translate of a sub-$A_0$-module.
\par\bigskip

Theorem~\ref{orbits} plays the role of Masser's bound \cite{masser} in  \cite{pz}: much more modest in scope, our result consequently admits a much simpler proof\footnote{Note that a (possibly) related argument of Stuhler using reduction theory is mentioned in \cite[p.154]{masser}.}.
The advantage of working over function fields is that an elementary argument by reduction gives a polynomial bound, thanks to the Riemann hypothesis for curves over finite fields.
Indeed, suppose that $M/K$ is finite.
At every place $w$ of good reduction prime to the order of $P$, the $N(P)$ points of $AP$ have distinct reductions, so that every such place has norm at least $N(P)^{1/m}$.
On the other hand, boundedness of torsion heights implies
that the genus of $M(P)$ is $O([M(P):M]^2)$, so that Hasse--Weil provides an upper bound for the norm of the smallest such place, and comparing the two bounds gives
the desired result. Lastly, the general case follows by specialization.

\subsubsection*{Funding}
The author was supported by ERC grant SharpOS No.~101087910
and by the ISF grant No.\ 2067/23.

\subsubsection*{AI declaration}

The novel ideas in this paper are the author's.\footnote{The general strategy is indeed that of Pila and Zannier: the extent of my debt to their ideas will be manifest to the reader.} 
The author used ChatGPT  Astra 6.2 and 6.3 to assist in working out some
technical details of his arguments, particularly in Lemma~\ref{growth} and in the specialization argument, as well as
in gathering references and correcting and (extensively) proofreading preliminary drafts. 

\section{Anderson modules}\label{sec:anderson}

Let $A$ be the ring of functions on a smooth projective geometrically
connected curve over $\F_q$ regular away from a closed point $\infty$.
As in the introduction, let $K=\operatorname{Frac}(A)$ and $\C=\widehat{\overline{K}}_\infty$.
We use the natural embedding $\iota\colon A\hookrightarrow \C$ and write
$p=\operatorname{char} \C$. 

An \emph{Anderson $A$-module}
$$\A=(\Ga^m,\Phi)$$
over $\C$ is given in
additive coordinates by an $\F_q$-algebra morphism
\[
\Phi\colon A\rightarrow \text{End}_{\F_q}(\Ga^m)\simeq M_m(\C\{\tau\})
\]
where $\tau(x)=x^q$ and
$\tau c=c^q\tau$. For each $a\in A$, the coefficient of $\tau^0$ is
the differential $d\Phi_a$ on $\Lie \A=\C^m$ and
$(d\Phi_a-\iota(a)I)^m=0$. 
Its  {\em Anderson motive} 
\[
M(\A)=\operatorname{Hom}_{\F_q}(\A,\Ga)
\]
consists of
$\F_q$-linear morphisms of algebraic groups. For $a\in A$, $c\in\C$ and $f\in M(\A)$, the actions are given by
\[
(af)(x)=f(\Phi_a(x)),\qquad (cf)(x)=cf(x),\qquad
(\tau f)(x)=f(x)^q.
\]
We say that $\A$ is \emph{abelian} if $M(\A)$ is a finite locally
free $A\otimes_{\F_q}\C$-module
(see, for instance, \cite[Definitions~5.2 and 5.5]{hj}). In this case, we
define the \emph{rank} of $\A$ by
$\operatorname{rk} \A:=\operatorname{rk}_{A\otimes_{\F_q}\C} M(\A)$.

Put $C_{\C}=C\times_{\F_q}\C$ and denote by $\sigma$ the
endomorphism of $C_{\C}$ induced by the $q$-power Frobenius
on $\C$ and the identity on $C$. We denote again by $\infty$
the pullback of the divisor $\infty$ to $C_{\C}$.

We say that $\A$ is \emph{pure} if $M(\A)$ extends to a vector
bundle $\mathcal M$ on $C_{\C}$ such that, for some positive
integers $k,\ell$, the map
\[
\tau^\ell\colon(\sigma^\ell)^*\mathcal M
    \rightarrow\mathcal M(k\infty)
\]
is an isomorphism in a neighbourhood of $\infty$
(see \cite[Definition~1.1]{bh-pure} for $\deg\infty=1$).

\begin{remark}
Equivalently, for abelian Anderson modules, purity can be defined in terms of lattices,
as in  Anderson's original definition in \cite[\S1.9]{anderson} for $A=\F_q[T]$.
Let $z_\infty$ be a uniformizer at $\infty$ and consider $\mathcal O_\infty:=
    \prod_{x\mid\infty}\widehat{\mathcal O}_{C_{\C},x}$ and $
    \mathcal K_\infty:=\mathcal O_\infty[1/z_\infty]$.
Then $\A$ is pure if and only if there exists a full
$\mathcal O_\infty$-lattice
$\mathcal L\subset M(\A)\otimes_{A\otimes_{\F_q}\C}\mathcal K_\infty$ such that, for some positive integers $k,\ell$, then
$\tau^\ell\mathcal L=z_\infty^{-k}\mathcal L$,
where $\tau^\ell\mathcal L$ denotes the
$\mathcal O_\infty$-span of the image of $\mathcal L$
under $\tau^\ell$.
\end{remark}

\begin{remark}
Taking determinants and comparing degrees, we obtain
\[
    \frac{k}{\ell}\deg(\infty)
    =\frac{\dim \A}{\operatorname{rk} \A}.
\]
This common rational number is called the \emph{weight} of $\A$.
In particular, a Drinfeld module of rank $r$ is pure of weight $1/r$. Since a direct sum of pure Anderson motives is pure
if and only if its summands have the same weight \cite[Remark~3.32]{gazda}, a product of Drinfeld modules is
pure if and only if its factors have the same rank, recovering
the hypothesis of \cite[Theorem~3.17]{bns}.
\end{remark}

The (Anderson) exponential of $\A$ is the unique entire $\F_q$-linear map 
\[
\exp\colon\Lie \A\rightarrow \A(\C)
\]
satisfying $d(\exp)_0=I$ and the functional equation
\[
 \exp(d\Phi_a z)=\Phi_a(\exp(z))
\quad\text{for }a\in A.
\]
We call $\A$ \emph{uniformizable} if $\exp$ is surjective. In this case
$\A(\C)\simeq\Lie \A/\Lambda$, where $\Lambda=\ker \exp$ is the discrete
period lattice with $A$ acting by $d\Phi$. 

Henceforth, we shall consider $\A$ \[
 \text{abelian, pure and uniformizable}
\]
of dimension $m\ge1$.

\subsection{Reduction to a polynomial coefficient ring}
Consider $A_0=\{a\in A:d\Phi_a=\iota(a)I\}$. Writing
$d\Phi_a=\iota(a)I+N_a$, we have
\[
    d\Phi_{a^{p^h}}=\iota(a)^{p^h}I+N_a^{p^h}
        =\iota(a^{p^h})I\qquad\text{for } p^h\ge m .
\]
In particular $A_0$ contains a nonconstant element.
For a subring $R\subset A$ containing
$\F_q$, a sub-$R$-module of $\A$ is a reduced connected algebraic
subgroup stable under $\Phi(R)$.

\begin{lem}\label{lem:restriction}
Let $T\in A$ be nonconstant. Then the restriction of $\A$ to
$\F_q[T]$ is a pure uniformizable abelian $T$-module with the
same exponential and period lattice.
\end{lem}

\begin{proof}
The finite morphism $T\colon C\rightarrow\mathbb P^1$ has pole divisor
$b\infty$ for some $b>0$. Hence $A$ is finite free over $\F_q[T]$
and $K_\infty$ is finite over $\F_q(\!(1/T)\!)$, so that their
completed algebraic closures coincide.

The vector bundle $T_*\mathcal M$ on $\mathbb P^1_{\C}$
extends the motive of the restriction of $\A$ to $\F_q[T]$,
which is therefore abelian. Iterating the purity condition
$b$ times gives $(\sigma^{b\ell})^*\mathcal M\simeq\mathcal M(bk\infty)$
in a neighbourhood of $\infty$. Since $T^*(\infty)=b\infty$,
the projection formula (see, for instance, \cite[Lemma~20.54.2]{stacks-project} in the rigid setting) gives
\[
    T_*(\mathcal M(bk\infty))
    \simeq T_*\bigl(\mathcal M\otimes T^*
    \mathcal O_{\mathbb P^1}(k\infty)\bigr)
    \simeq (T_*\mathcal M)(k\infty).
\]
Moreover, since $T$ is defined over $\F_q$, (flat) base change gives $T_*(\sigma^{b\ell})^*\mathcal M
\simeq(\sigma^{b\ell})^*T_*\mathcal M$. We thus obtain
\[
    (\sigma^{b\ell})^*T_*\mathcal M
    \simeq (T_*\mathcal M)(k\infty)
\]
in a neighbourhood of infinity on $\mathbb P^1_{\C}$, so that we have showed purity. The remaining assertions follow from
the uniqueness of the exponential.
\end{proof}

\begin{lem}\label{lem:scalar}
There exist a nonconstant $S\in A_0$ and $\F_q$-linear
additive coordinates on $\A$ in which
\begin{equation}\label{eq:scalar}
    \Phi_S(x)=\iota(S)x+\sum_{j=1}^e C_jx^{[q^j]}\qquad\text{for}
    \quad C_e\in{\rm GL}_m(\C),
\end{equation}
for some $e>0$, where $x^{[q^j]}$ denotes the coordinatewise
$q^j$-th power of $x$.

Moreover, if $\A$ is defined over a field $M\subset\C$
containing $K$, the change of coordinates can be chosen over a finite extension of $M$.
\end{lem}

\begin{proof}
Choose a nonconstant $T\in A_0$. By Lemma~\ref{lem:restriction},
the restriction of $\A$ to $\F_q[T]$ is pure.
By \cite[Theorem~5.5]{cm}, after a finite
extension of the field of definition, there exist $\F_q$-linear additive coordinates in which the highest Frobenius coefficient
of $\Phi_{T^i}$ is invertible for some $i>0$. 
Taking $S=T^i\in A_0$ gives \eqref{eq:scalar}.
Finally, $e>0$, since otherwise $S-\iota(S)$ would
annihilate the coordinate functions, contradicting
the torsion-freeness of $M(\A)$ over $\C[S]$.
\end{proof}

From now on, we shall fix $S$ and coordinates as in
Lemma~\ref{lem:scalar}, and set
\[
    s:=\iota(S),\qquad B:=\F_q[S],\qquad F:=\Phi_S.
\]
We identify $B$ with $\F_q[s]$ via $\iota$ and set
$k:=\F_q(s)$ and $k_\infty:=\F_q(\!(1/s)\!)$, with
$|s|=q$. Since $B\subset A_0$, we have
\begin{equation}\label{eq:Baction}
    \exp(b(s)z)=\Phi_b(\exp(z))
    \quad\text{for } b\in B.
\end{equation}
Moreover, by Anderson's uniformization theorem \cite[Theorem~4]{anderson}, the period lattice $\Lambda$ is a finite free $B$-module.

\section{Rigid analytic Pila--Wilkie}\label{sec:pw}

We shall endow $\C^n$ with the maximum norm
$\norm v:=\max_{1\le i\le n}|v_i|$ for $v=(v_1,\dots,v_n)$.
For $R\in|k_\infty^\times|$, we denote by $\mathbb D_R^n$
the closed rigid analytic polydisk of radius $R$ centered at
the origin in $(\mathbb A^n_{k_\infty})^{\rm an}$, namely, $$\mathbb D_R^n:=\operatorname{Sp} k_\infty\langle R^{-1}v\rangle$$ 
where
$k_\infty\langle R^{-1}v\rangle$  denotes the Tate algebra of power series $\sum_{\nu\in\mathbb N^n}c_\nu v^\nu$ satisfying
$|c_\nu|R^{|\nu|}\to0$ as $|\nu|\to\infty$.
In particular,
$\mathbb D_R^n(\C)=\{v\in\C^n:\norm v\le R\}$.

As in \cite[Definition~5.1.1]{bk}, we say that an irreducible
closed analytic subspace $Z$ of a polydisk is \emph{algebraic}
if $\dim Z=\dim\Zar{Z}$.
In general, a closed analytic subspace is said to be
\emph{algebraic} if each of its irreducible components is algebraic.

We shall use the following form of the rigid analytic
Pila--Wilkie theorem.

For $u=f/g\in k^\times$, with $f,g\in\F_q[s]$ coprime,
we set $H(u):=q^{\max\{\deg f,\deg g\}}$.
For $v\in k^n$ we put $H(v):=\max_i H(v_i)$ and $H(0):=1$.

\begin{theorem}\label{pw}
Let $Y\subset\mathbb D_q^n:=\{v\in\C^n:\|v\|\le q\}$ be a closed rigid analytic subspace
over $k_\infty$. For every $\varepsilon>0$ and $H\ge1$,
the set
\[
    \big\{v\in Y(k_\infty)\cap k^n:
    \norm v\le1,\ H(v)\le H\big\}
\]
is contained in the union of
$O_{Y,\varepsilon}(H^\varepsilon)$ irreducible algebraic
subvarieties $Z\subset\mathbb A^n_{\C}$.
For each such $Z$, a nonempty admissible open of $Z^{\rm an}$ is contained in $Y_{\C}$.
\end{theorem}

\begin{proof}
We apply \cite[Theorem~5.1.3]{bk} with $t=1/s$, $f_i=tv_i$
and height $qH$, obtaining a covering by
$O_{Y,\varepsilon}(H^\varepsilon)$ equidimensional algebraic
fibers belonging to finitely many families.

By the stratified Noether normalization in the proof of
\cite[Proposition~5.1.5]{bk}, the affinoid algebra $R$ of
each geometric fiber of dimension $d$ is finite over a
$d$-dimensional Tate algebra $\mathbb T$, with a uniformly bounded
number of module generators. By equidimensionality and
\cite[Lemma~2.1.5]{conrad}, every minimal prime of $R$
contracts to zero in $\mathbb T$. Their number is thus uniformly bounded by
$\dim_{\operatorname{Frac}(\mathbb T)}
  (R\otimes_{\mathbb T}\operatorname{Frac}(\mathbb T))$.
Lastly, each geometric irreducible component has the same
dimension as its Zariski closure $Z$, hence contains a
nonempty admissible open of $Z^{\rm an}$ by
\cite[Corollary~2.2.7]{conrad}.
\end{proof}

\subsection{Period coordinates}
Fix a $B$-basis $\lambda_1,\ldots,\lambda_r$ of $\Lambda$ and set
\[
   \ell\colon \C^r\rightarrow\Lie \A,\qquad
v\mapsto \sum_{i=1}^{r}v_i\lambda_i .
\]
Since $B\subset A_0$, the action of $c\in B$ on each period is multiplication by $c(s)$. For a nonzero $b\in B$ denote $\A[b]=\ker\Phi_b$.
By the \emph{$B$-order} of a $B$-torsion point $P$ we shall mean  the monic generator of $\operatorname{Ann}_B(P)$. We denote by $$\A_{\rm tor}:=\bigcup_{0\ne a\in A}\A[a](\C)$$
the subgroup of torsion points of $\A$.

\begin{lem}\label{period-coords}
The $A$-torsion and the $B$-torsion of $\A$ coincide, and
$\exp\circ\ell$ induces a bijection
\[
\big\{v\in k^r:\norm v<1\big\}
\simeq \A_{\text{tor}}.
\]
Moreover, if $v$ corresponds to $P$, then
$H(v)\le\#(BP)$.
\end{lem}

\begin{proof}
Since $A/aA$ is finite for every nonzero $a\in A$, we have
$aA\cap B\ne0$, so that the $A$-torsion coincides with the $B$-torsion.

By uniformizability and \eqref{eq:Baction},
\[
    \exp^{-1}(\A_{\rm tor})
    =\bigcup_{0\ne b\in B}b(s)^{-1}\Lambda
    =\ell(k^r).
\]
Since the $\lambda_i$ are $B$-linearly independent, they are
also $k$-linearly independent. Thus $\ell$ is injective on
$k^r$ and $\exp\circ\ell$ induces a bijection $k^r/B^r\simeq \A_{\rm tor}$.
By polynomial division, each class admits a unique representative
of norm strictly less than one.

Lastly, if $b$ is the $B$-order of $P$, then $b(s)v\in B^r$. Since $\norm v<1$, then $H(v)\le q^{\deg b}=\#(BP)$.
\end{proof}

The tuples of Lemma~\ref{period-coords} are $k$-rational, but the
equations obtained by pulling back a variety under $\exp\circ\ell$
have coefficients in $\C$. We will use the following observation.

\begin{lem}\label{descent}
Let $\mathbb D$ be a closed polydisk over $k_\infty$ of polyradius
in $|k_\infty^\times|$, and $Z\subset\mathbb D_{\C}$ a closed analytic
subspace. There is a closed analytic subspace $Y\subset\mathbb D$
such that $Y_{\C}\subset Z$ and $Y(k_\infty)=Z(\C)\cap\mathbb D(k_\infty)$.
\end{lem}

\begin{proof}
Without loss of generality, we deal with the case of $Z$  defined by a single
equation $f=\sum_\nu a_\nu w^\nu\in\C\langle w\rangle$.
Fix an orthogonal $k_\infty$-basis $(u_i)_i$ of the vector
space spanned by the coefficients $a_\nu$. Writing
$a_\nu=\sum_i c_{\nu i}u_i$, with $c_{\nu i}\in k_\infty$, we have
$f=\sum_i u_i f_i$ where $
f_i:=\sum_\nu c_{\nu i}w^\nu\in k_\infty\langle w\rangle$.
By orthogonality, $|c_{\nu i}u_i|\leq |a_\nu|$. Since
$a_\nu\to 0$ and each $a_\nu$ is a finite linear combination
of the $u_i$, we have the Gauss norm of $u_i f_i$ goes to $0$, i.e., the series converges in the Gauss norm
(see ~\cite[proof of Lemma~3.3.1]{conrad}).

Let $Y$ be the closed analytic subspace of $\mathbb D$ defined
by the equations $f_i=0$. Since ideals in the Tate algebra
are closed, $Y_{\C}\subseteq Z$. Moreover, for every
$w\in\mathbb D(k_\infty)$, orthogonality gives $f(w)=0$ if and only if $f_i(w)=0$ for all $i$.
\end{proof}

\section{Ax--Lindemann for the Anderson exponential}\label{sec:al}

This section is devoted to the proof of  Theorem~\ref{main}.

\begin{theorem}[Ax--Lindemann]\label{thm:al}
Let $X\subset \A$ be a closed algebraic subvariety and let $W$
be a maximal irreducible algebraic subvariety of $\exp^{-1}(X)$.
Then there exist a sub-$A_0$-module $G\subset \A$ and
$w_0\in\Lie \A$ such that
\[
\exp(W)=\exp(w_0)+G(\C).
\]
\end{theorem}

Set $D=\deg F=q^e=p^g$ and $\alpha=\log D/\log|s|$ in
\eqref{eq:scalar}. For an entire function $f$ of one variable, we denote by
$\norm{f}_R$ its Gauss norm on the closed disc of radius $R$.
We also put $\log^+x:=\log\max\{1,x\}$.

The functional equation $\exp(sz)=F(\exp(z))$ immediately gives
\begin{equation}\label{eq:growth}
    \sup_{\norm z\le R}\log^+\norm{\exp(z)}\ll R^\alpha.
\end{equation}
Indeed, denoting the left-hand side by $M(R)$, we have
$M(|s|R)\le DM(R)+O(1)$, and the assertion follows by
iteration, since $|s|^\alpha=D$.

The following lemma shows that a smaller growth rate forces
vanishing.

\begin{lem}\label{growth}
Let $v\in\Lie \A$ and  $P\colon \A\rightarrow \Ga$ be an additive polynomial.
If
$\log^+\norm{P(\exp(uv))}_R=o(R^\alpha)$,
then $P$ vanishes identically on $\exp(\C v)$.
\end{lem}

\begin{proof}
Fix $v\in\Lie \A$ and, for every additive polynomial $Q\colon \A\rightarrow\Ga$,
put $f_Q(u):=Q(\exp(uv))$. For $k\ge0$, consider the
$\C$-vector space
\[
    V_k:=\big\{Q\colon \A\rightarrow\Ga\text{ additive}:
    \deg Q<D^k,\quad \log^+\norm{f_Q}_R=o(R^\alpha)\big\}.
\]

 By the invertibility of $C_e$ and
the functional equation of $\exp$, we see that the linear operator $L\colon Q\mapsto Q\circ F$ satisfies $\deg(LQ)=D\deg Q$ and $f_{LQ}(u)=f_Q(su)$ for every nonzero $Q$.
It therefore induces the injections
\[
    V_k/V_{k-1}\hookrightarrow V_{k+1}/V_k
    \qquad\text{for }k\ge1.
\]
Since $D=p^g$, we have  $\dim V_k/V_{k-1}\le mg$, corresponding to the coefficients of the
monomials $x_i^{p^j}$ with $(k-1)g\le j<kg$.
Hence the dimensions stabilize, and
\[
    V_{k+1}=V_k+LV_k
\]
for all sufficiently large $k$.
Fix such a $k$ with $P\in V_k$ and choose a basis
$Q_1,\ldots,Q_a$ of $V_k$. Since $Q_i^D\in V_{k+1}$,
we obtain
\[
    f_{Q_i}(u)^D
    =\sum_{j=1}^a\bigl(a_{ij}f_{Q_j}(u)
    +b_{ij}f_{Q_j}(su)\bigr),
    \quad\text{for } a_{ij},b_{ij}\in\C.
\]
Putting $\lambda(R):=\max_i\log^+\norm{f_{Q_i}}_R$
and taking Gauss norms gives
$D\lambda(R)\le\lambda(|s|R)+O(1)$.
Iterating, we find
\[
    \lambda(R)\le D^{-n}\lambda(|s|^nR)+O(1)
\]
uniformly in $n$ and $R$. Since $\lambda(R)=o(R^\alpha)$
and $D=|s|^\alpha$, letting $n\to\infty$ shows that
$\lambda$ is bounded. Thus each $f_{Q_i}$ is a bounded
entire function vanishing at the origin, hence identically
zero: in particular, $f_P=0$.
\end{proof}

Let us now briefly recall some notions  \cite[\S3.1.2]{bns-as} we will need in the following lemma.

A \emph{Hasse--Schmidt foliation} $\mathcal F$ of rank $r$
on an affine variety $X=\operatorname{Spec}R$ is given by
a $\C$-algebra morphism
\[
\theta_h\colon R\rightarrow R[\![h_1,\ldots,h_r]\!]
\]
such that
$\theta_0=\mathrm{id}$ and $\theta_t\circ\theta_h=\theta_{t+h}$,
where $\theta_t$ acts coefficientwise. For $x\in X(\C)$, the \emph{formal leaf} of $\mathcal F$
through $x$ is parametrized by  $\operatorname{Spf}\C[\![h_1,\ldots,h_r]\!]
\rightarrow X$ induced by 
$f\mapsto\theta_h(f)(x)$.

For a closed subvariety $V\subset X$ with  ideal $I(V)\subset R$ and $x\in V(\C)$,
the dimension of the intersection of $V$ with the leaf
of $\mathcal F$ through $x$ is defined by
\[
    \dim_x(\mathcal F\cap V):=
    \dim\frac{\C[\![h_1,\ldots,h_r]\!]}
    {(\theta_h(f)(x):f\in I(V))}.
\]
By \cite[Proposition~3.2]{bns-as}, for every $k\ge0$
the locus
$\{x\in V:\dim_x(\mathcal F\cap V)\ge k\}$
is Zariski closed in $V$.

\smallskip

For $W\subset\Lie\A$  an irreducible closed algebraic subvariety, we now set $Y=\Zar{\exp(W)}$ and
$H=\Stab_{\A}(Y)_{\rm red}$.

\begin{lem}\label{fibers}
Let $D'\subset W$ be an irreducible algebraic curve
meeting the smooth locus $W^{\rm sm}$. If
$P\colon\A\rightarrow\Ga$ is an additive polynomial vanishing
on $H$, then $(P\circ\exp)|_{D'}$ is algebraic over
$\C(D')$.
\end{lem}

\begin{proof}
Put $U=W^{\rm sm}$ and $d=\dim W$. The translations
$(z,y)\mapsto(z+h,y+\exp(h))$
define a Hasse--Schmidt foliation of rank $m$ on
$\Lie\A\times\A$. Indeed, each coefficient in $h$
is regular in $(z,y)$, and additivity of $\exp$
gives iterativity. Notice that the leaf
through $(w,y)$ is  simply the graph of
$z\mapsto y+\exp(z-w)$.

Applying \cite[Proposition~3.2]{bns-as} to $W\times Y$
with $k=d$, 
we deduce that the locus
\[
    Z:=\{(w,y)\in U\times Y:
    \dim_w\{w'\in W:y+\exp(w'-w)\in Y\}=d\}
\]
is Zariski closed in $U\times Y$. 
We claim that
\[
    Z_w(\C)=\exp(w)+H(\C)
    \qquad\text{for }w\in U(\C).
\]
In fact, since $W$ is smooth of dimension $d$ at $w$,
the dimension condition defining $Z$ is equivalent to
$y+\exp(w'-w)\in Y$ for all $w'$ in a neighbourhood
of $w$. Since $W$ is irreducible, the rigid analytic
identity principle \cite[Lemma~2.2.3 and
Theorem~2.3.1]{conrad} implies that this inclusion
holds for every $w'\in W$. By additivity of $\exp$
and Zariski density of $\exp(W)$ in $Y$, this is
equivalent to
\[
    Y+y-\exp(w)\subseteq Y.
\]
The inclusion is actually an equality, as translation
by $y-\exp(w)$ has order dividing $p$. This gives the claim.

Now let $D'$ and $P$ be as in the statement.
By the claim, the image of $Z|_{D'\cap U}$ under $(w,y)\mapsto(w,P(y))$
is the graph of $P\circ\exp$ over $D'\cap U$, and, by Chevalley's theorem this graph is constructible.
Since its nonempty fibers over $D'$ are singletons,
its Zariski closure has dimension one. Thus
$P\circ\exp$ is algebraic over $\C(D')$.
\end{proof}

\begin{lem}\label{polar}
Fix $w_0\in W(\C)$. The $\C$-linear subspace
\[
    V:=\big \{v\in\Lie \A:\exp(\C v)\subset H(\C)\big \}
\]
contains $W-w_0$.
\end{lem}

\begin{proof}
The linearity of $V$ follows  from the additivity of $\exp$.
Since $V$ is a $\C$-vector subspace of $\Lie\A$, we get  a decomposition
$\Lie\A=V\oplus V'$. Let $\rho\colon\Lie\A\rightarrow V'$ be the
projection defined by $\rho(v+v')=v'$ for $v\in V$ and $v'\in V'$, and suppose that $\rho|_W$ is nonconstant. By taking general
hyperplane sections through a smooth point of $W$, we obtain
an irreducible curve $D'\subset W$ through that point on which $\rho$ is nonconstant.

We write at a pole of $\rho|_{D'}$ on the smooth projective model of
$D'$ (and in a local parameter $z$)
$\rho(w(z))=vz^{-n}+r(z)$ for $
    v\ne0$, $n\ge1$ and $\norm{r(z)}=O(|z|^{1-n})$.
Since $v$ belongs to the (fixed) complement of $V$, it is easy to see that there exists
an additive polynomial $P$ vanishing on $H$ such that
$P(\exp(uv))$ is not identically zero. 

On the other hand, since $w-\rho(w)\in V$, we have
$P(\exp(\rho(w)))=P(\exp(w))$.
By Lemma~\ref{fibers}, this function is algebraic over
$\C(D')$ and hence has at most polynomial growth at the pole.
Thus, by additivity and \eqref{eq:growth},
\[
\log^+|P(\exp(vz^{-n}))|
    \ll \log|z|^{-1}+|z|^{-(n-1)\alpha}
    =o(|z|^{-n\alpha}).
\]
By setting $u=z^{-n}$ and applying the maximum modulus principle,
we obtain
\[
    \log^+\norm{P(\exp(uv))}_R=o(R^\alpha),
\]
contradicting Lemma~\ref{growth}.
Hence $\rho(W)=\{\rho(w_0)\}$.
\end{proof}

\begin{proof}[Proof of Theorem~\ref{thm:al}]
Let $V_0$ be the linear span of $W-w_0$ and $G=\Zar{\exp(V_0)}$.
It is an algebraic subgroup by additivity, irreducible by the
identity principle on $V_0$, and stable under $\Phi(A_0)$ because
$\exp(d\Phi_a z)=\Phi_a(\exp(z))$. Lemma~\ref{polar} gives $G\subset H$.
Thus $Y\subset \exp(w_0)+G\subset Y$.

Differentiation gives $V_0\subset\Lie G$. Over $\F_q[S]$, $\A$ is
abelian and uniformizable by restriction as above, and $G$ is a
submodule since $S\in A_0$. Submodules of a uniformizable abelian
$T$-module are uniformizable \cite[Remark~2.1.1]{bp}. By functoriality,
$\exp(\Lie G)=G(\C)$. Thus $w_0+\Lie G$ contains $W$ and maps into $Y$.
By maximality, $W=w_0+\Lie G$, so that
$\exp(W)=\exp(w_0)+G(\C)$.
\end{proof}

\begin{cor}\label{pieces}
Let $Z\subset\C^b$ be an irreducible algebraic subvariety and
$\lambda\colon \C^b\rightarrow \Lie \A$ a linear map nonconstant on $Z$.
For every nonempty admissible open $U\subset Z^{\rm an}$,
$\Zar{\exp(\lambda(U))}$ is a translate of a positive dimensional sub-$A_0$-module.
\end{cor}

\begin{proof}
Put $W=\Zar{\lambda(Z)}$. By the identity principle on $Z$, we have $\Zar{\exp(\lambda(U))}=\Zar{\exp(\lambda(Z))}$.
Since, by Chevalley's
theorem, $\lambda(Z)$ contains a dense open of $W$, the identity principle on $W$ identifies the latter
with $\Zar{\exp(W)}$.
The proof of Theorem~\ref{thm:al}, up to the use of maximality,
shows that this is a translate of a sub-$A_0$-module $G$ with
$\dim G\ge\dim W>0$.
\end{proof}

\section{Large Galois orbits}\label{sec:orbits}

Let $M\subset \C$ be a field of definition of $\A$ containing $K$.
For a torsion point $P$ put $\mathfrak a_P=\operatorname{Ann}_A(P)$,
so that $N(P)=\#(A/\mathfrak a_P)$.

\begin{proposition}\label{prop:orbits}
If $M/K$ is finitely generated, then for every torsion point $P$ of $\A$,
\[
   \#\bigl(\operatorname{Gal}(M^{\rm sep}/M)\cdot P\bigr)
     =[M(P):M]\gg_{\A,M} N(P)^{1/(4m)}.
\]
\end{proposition}
By Lemma~\ref{lem:scalar}, there is a finite extension
$M'/M$ over which the change of coordinates $u$ giving
\eqref{eq:scalar} is defined. Since $u$ preserves the
annihilator of $P$ and
\[
    [M'(u(P)):M']=[M'(P):M']\le [M(P):M],
\]
it is enough to prove the proposition over $M'$, and we  therefore assume that the coordinates of
\eqref{eq:scalar} are defined over $M$.

For $0\ne b\in B$ of degree $n$, the highest term of $\Phi_b$
comes from the $n$-fold iterate of $F$ and has invertible matrix: therefore the  equations $\Phi_b(x)=0$ have no common zero at infinity. Their Jacobian is $b(s)I$, so $\A[b]$ is proper and
\'etale, hence finite \'etale, and this property descends to the original
field. Lemma~\ref{period-coords} now gives the asserted equality
of orbit size and degree.

\begin{lem}\label{localfield}
Suppose $M/K$ is finite and let $v\mid\infty$ be the place induced
by $M\subset \C$. All torsion points of $\A$ lie in a single finite
extension of $M_v$.
\end{lem}
\begin{proof}
Write $\exp(z)=\sum_{n\ge0}D_n z^{[q^n]}$ with $D_0=I$. Comparing
coefficients in \eqref{eq:scalar} gives, for $n>0$,
\[
       (s^{q^n}-s)D_n
       =\sum_{j=1}^{\min(n,e)} C_j D_{n-j}^{[q^j]} .
\]
Since $s^{q^n}\ne s$, induction gives $D_n\in\operatorname{Mat}_m(M)$.
The inverse series $\log_{\A}$ also has coefficients in $M$.

Choose $h$ large enough that all $s^{-h}\lambda_i$ lie in a ball
on which $\log_{\A}\circ \exp$ is the identity. Then
$u_i=\exp(s^{-h}\lambda_i)$ belongs to $\A[S^h]$ by \eqref{eq:Baction}.
The field $M'_v=M_v(u_1,\ldots,u_r)$ is finite over $M_v$, hence
complete. Hence $\lambda_i=s^h\log_{\A}(u_i)\in(M'_v)^m$.
By Lemma~\ref{period-coords} every torsion point is the value of the
 series $\exp$ at a $k$-linear combination of these periods: all such values lie in $\A(M'_v)$.
\end{proof}

\begin{proof}[Proof of Proposition~\ref{prop:orbits} for $M/K$ finite]
We set some notation first. Let us write $L=M(P)$, $D=[L:M]$, $N=N(P)$ and $k_L$ for the  constant field of $L$.

Lemma~\ref{localfield} gives $L\subset M'_v$.
Reduction embeds $k_L$ into the residue field of $M'_v$, since every
nonzero constant is a root of unity. Hence $Q=\#k_L$ is bounded
independently of $P$.

\proofstep{The genus bound}
Let $C_L$ be the smooth projective curve over $k_L$ with function field
$L$. We claim that $g(C_L)\ll D^2$. Indeed, $P$ is preperiodic
under $F$, since $BP$ is finite, and so its canonical height for $F$ vanishes. By \cite[Th\'eor\`eme~0]{den-height}, applied
over $B$ using the invertibility of $C_e$, the logarithmic Weil
height $h([1:P])$ is bounded independently of $P$.

Fix generators $\xi_1,\ldots,\xi_a$ of $M$ over $\F_q$. For
the height normalized over $k=\F_q(s)$, the common pole divisor
$\Delta_P$ of the coordinates of $P$ satisfies
\[
  [k_L:\F_q]\deg_{k_L}\Delta_P
   =\sum_w [\kappa(w):\F_q]\max(0,-w(P_1),\ldots,-w(P_m))
   =[L:k]h([1:P])\ll D 
\]
where $w$ runs through the normalized discrete valuations of $L$.
Applying the same formula to the fixed $\xi_i$ shows that adjoining
them still gives a common pole divisor of degree $O(D)$. Notice that the map
$[1:\xi_1:\cdots:\xi_a:P_1:\cdots:P_m]$ is birational onto its
image, as its coordinates generate $L$ over $k_L$. Now, hyperplane
sections pull back to divisors of degree $O(D)$. Hence the image has degree $d\ll D$. Over $\overline{k}_L$,
successive general linear projections give a birational plane
model $Y$ of degree $d$, see \cite[Lemma~43.23.2(1)]{stacks-project}.
Since $(C_L)_{\overline{k}_L}$ is the normalization of $Y$,
it follows from \cite[Lemmas~53.18.4 and~53.9.3]{stacks-project} that
\[
    g(C_L)\le p_a(Y)=\frac{(d-1)(d-2)}{2}\ll D^2
\]
where $p_a(Y)$ denotes the arithmetic genus of $Y$.

\proofstep{Excluding the bad places}
Let $b$ be the monic generator of $\mathfrak a_P\cap B$. Since
$B/(b)$ embeds into $A/\mathfrak a_P$, we have
$\deg_S b\le\log_q N$.

Fix a finite set $\Sigma$ of places of $M$ containing those
above $\infty$ and all poles of the entries of
$C_1,\ldots,C_e,\allowbreak C_e^{-1}$. On $C_L$ we exclude the points
above $\Sigma$ and the zeros of $b(s)$.

There are $O(D)$ geometric points above $\Sigma$. Moreover,
the zeros of $b(s)$ lie in at most $\deg_S b$ fibers of the
morphism $s\colon C_L\rightarrow\mathbb P^1_{k_L}$
whose degree is $[L:k_L(s)]\le [L:k]\ll D$. Thus the total
number $H$ of excluded geometric points satisfies
\[
    H\ll D(1+\deg_S b)\ll D(1+\log_q N).
\]

\proofstep{Choice of a place of small norm}
We now use the Hasse--Weil bound to find a place of $L$ of small norm outside the excluded set. Recall that, for
every $j\ge1$, the Hasse--Weil bound
(see, for instance, \cite[Proposition~5.11]{rosen}) gives
\[
    \left|\#C_L(\F_{Q^j})-(Q^j+1)\right|
    \le 2g(C_L)Q^{j/2}.
\]
In particular, whenever $Q^{j/2}\ge4g(C_L)$, we have
$\#C_L(\F_{Q^j})\ge \frac{Q^j}{2}+1$.
Choose the smallest positive integer $j$ such that $Q^{j/2}\ge4g(C_L)$ and $Q^j\ge 2H$.
Then $C_L$ has more than $H$ points over $\F_{Q^j}$, and at least one of them lies outside the excluded set.
Let $w$ be the corresponding place of $L$.

By the minimality of $j$ and the uniform boundedness
of $Q$, we get
\[
    \#\kappa(w)\le Q^j
    \ll 1+g(C_L)^2+H
    \ll D^4+D(1+\log_q N).
\]

\proofstep{Injectivity of reduction}
Since $C_e$ and $C_e^{-1}$ are integral at $w$, multiplication by
$C_e$ preserves the maximum norm. Thus for $\|x\|_w>1$ the highest
term in \eqref{eq:scalar} strictly dominates the others and
$\|F(x)\|_w=\|x\|_w^{q^e}$. Since $AP$ is finite and stable under $F$, every point of
$AP$ is integral at $w$.

We show that reduction modulo $w$ is injective on $AP$.
Indeed, let $x\in AP$ reduce to zero. Since $b$ annihilates
$AP$, we have $\Phi_b(x)=0$. Moreover, the coefficients of
$\Phi_b$ are integral at $w$ and $b(s)$ is a unit. Hence $\|x\|_w=\|b(s)x\|_w
    =\|\Phi_b(x)-b(s)x\|_w
    \le \|x\|_w^q$.
As $\|x\|_w<1$, it follows that $x=0$.

\proofstep{The Galois orbit lower bound}
Reduction embeds $AP$ into $\kappa(w)^m$, giving
\[
    N\le\#\kappa(w)^m\qquad\text{and}\qquad
    N^{1/m}\ll D^4+D(1+\log_q N)\ .
\]
Since $1+\log_q N\ll N^{3/(4m)}$, dividing by $D^4$ and
setting $x=N^{1/(4m)}/D$ yields
$x^4\ll 1+x^3$.
Thus $x\ll1$, so that  $[M(P):M]\gg N(P)^{1/(4m)}$.
\end{proof}

\begin{proof}[Passage to finitely generated $M/K$]
Let $U$ be a normal integral affine $K$-variety with function
field $M$. Shrinking $U$, we can assume that the $A$-action
extends over $U$ and that $C_e$ is everywhere invertible.

\proofstep{Choice of a uniformizable fiber}
The resulting family of $B$-modules is abelian. Indeed, by
the invertibility of $C_e$, successive elimination of the
highest Frobenius terms shows that
$x_i^{q^j}$ for $1\le i\le m$ and $0\le j<e$, form a basis of its motive over $\mathcal O(U)[S]$.

The point $x\in U(\C)$ induced by $M\hookrightarrow\C$
has uniformizable fiber. By \cite[Corollary~5.8 and
Theorem~8.15]{bh}, we still have uniformizability  in an analytic
neighbourhood of $x$.

Let $V\subset U_{\overline K}$ be the Zariski closure of $x$
over $\overline K$. Since $\overline K$ is perfect, $V$ admits
\'etale coordinates on a dense open subset, 
containing $x$. By the inverse function theorem and the density of $\overline K$ in $\C$, we can thus approximate $x$ by
points of $V(\overline K)$.

Fix such a point $u$ sufficiently close to $x$ so that
$\A_u$ is uniformizable, and set $M_0=K(u)$.

\proofstep{Specialization of torsion points}
Let $b$ denote the $B$-order of $P$. Again, $\A[b]$ is finite \'etale over $U$. Since $U$ is normal, the connected
component containing $P$ is integral and has degree
$[M(P):M]$ over $U$.
Fix a closed point $P_0$ of this component above $u$. Then
\[
[M_0(P_0):M_0]\le [M(P):M]\;.
\]
For every $a\in A$, the endomorphism $\Phi_a$ preserves
$\A[b]$. Since $\A[b]$ is finite \'etale over $U$, its zero
section is clopen, and so is its inverse image under $\Phi_a$. As $P$ and $P_0$ belong to the same connected
component, we obtain
$\Phi_a(P)=0$ if and only if $\Phi_a(P_0)=0$.
Thus $\operatorname{Ann}_A(P_0)=\operatorname{Ann}_A(P)$,
and in particular $N(P_0)=N(P)$.

Applying the finite extension case to the fixed fiber $\A_u$, we obtain
\[
[M(P):M]\ge [M_0(P_0):M_0]
\gg N(P_0)^{1/(4m)}=N(P)^{1/(4m)}
\]
as desired.
\end{proof}

\section{Manin--Mumford}\label{sec:mm}

\begin{restatethm}{mm}{Manin--Mumford}
Let $\A$ be an abelian, pure and uniformizable Anderson module of dimension $m\ge 1$, and let $X\subset \A$ be an irreducible closed algebraic subvariety.
If $X\cap \A_{\rm tor}$ is Zariski dense in $X$, then
$X=P+H$ for a torsion point $P$ and a sub-$A_0$-module $H$.
\end{restatethm}

Every $B$-submodule $H$ of $\A$ is a sub-$A_0$-module: indeed, $H$
is uniformizable by \cite[Remark~2.1.1]{bp}. Thus every point of
$H(\C)$ is $\exp(z)$ for some $z\in\Lie H$, and for $a\in A_0$ we get
$\Phi_a(\exp(z))=\exp(\iota(a)z)\in H(\C)$.
\\

The following lemma is the analog of the classical result on the Ueno locus of a subvariety of an abelian variety
as, for instance, in \cite[proof of Theorem~5.1]{scanlon-survey}.

\begin{lem}\label{l:6.1}
Let $X\subset \A$ be irreducible and closed. The union $D_X$ of all
positive dimensional $B$-submodule translates contained in $X$ is
Zariski closed. If $D_X=X$, a positive dimensional $B$-submodule
stabilizes $X$.
\end{lem}

\begin{proof}
Consider 
\[
    I=\{(x,[v])\in X\times\mathbb P(\Lie\A):
    x+\exp(uv)\in X\text{ for every }u\in\C\}.
\]
For every $f\in I(X)$, the coefficient of $u^n$ in
$f(x+\exp(uv))$ is a polynomial in $(x,v)$, homogeneous
of degree $n$ in $v$. Thus $I$ is Zariski closed.

By Corollary~\ref{pieces}, we have that $\Zar{\exp(\C v)}$ is a
positive dimensional $B$-submodule for every nonzero $v$.
On the other hand, every $B$-submodule $H$ satisfies
$\exp(\Lie H)=H(\C)$. Hence $D_X$ consists of the projection of $I$ onto $X$, and is therefore closed.

By \cite[Corollary~3.3.6]{anderson}, one has that the period lattice $\Lambda\cap\Lie H$ of every $B$-submodule $H$ spans $\Lie H$ over $\C$. Since $\Lambda$ is indeed countable and
$H(\C)=\exp(\Lie H)$, there are only countably many $B$-submodules of $\A$.
If $D_X=X$, we can thus write
\[
    X=\bigcup_{\dim H>0} X_H,\qquad\text{for}\;\;\;
    X_H:=\{x\in X:x+H\subseteq X\}
        =\bigcap_{h\in H(\C)}(X-h).
\]
Since $X$ is irreducible and $\C$ is uncountable,
one of the closed subsets $X_H$ must equal $X$, which implies $X+H=X$.
\end{proof}

We now prove the analog of the finiteness of torsion points outside the Ueno locus, following  \cite[\S3]{pz}, i.e., we compare the upper bound given  by Pila--Wilkie with the lower bound. However, let us remark that in our setting it is crucial to use the refinement in blocks of Pila--Wilkie.

\begin{lem}\label{off}
With the notation and hypotheses of Lemma~\ref{l:6.1},
 $(X-D_X)\cap \A_{\rm tor}$ is finite.
\end{lem}
\begin{proof}
Consider the  map $\pi=\exp\circ\ell$. We first show that for every $\varepsilon>0$ and $H\ge 1$
\begin{equation}\label{e:count}
    \#\{v\in k^r:\norm v<1,\ H(v)\le H,\
    \pi(v)\in X\setminus D_X\}
    \ll_{\A,X,\varepsilon} H^\varepsilon.
\end{equation}

Since $\pi$ is entire, Lemma~\ref{descent} gives a closed rigid
analytic subspace $Y\subset\mathbb D_q^r$ over $k_\infty$
such that $Y_{\C}\subseteq\pi^{-1}(X)$ and $Y$ contains all the rational points we need to consider.

We now apply Theorem~\ref{pw} to $Y$: it covers the counted points by
$O_{Y,\varepsilon}(H^\varepsilon)$ irreducible algebraic varieties
$Z$, each with a nonempty admissible open mapped by $\exp\circ\ell$ into $X$. 

If $\ell|_Z$ is nonconstant, Corollary~\ref{pieces} puts
 $\pi(Z)$ in a positive dimensional sub-$A_0$-module translate
contained in $X$, hence in $D_X$ since $B\subset A_0$.
If $\ell|_Z$ is constant, $Z$ contains, by injectivity of $\ell$ on $k^r$ in Lemma~\ref{period-coords}, at most one $k$-rational tuple.
Thus each $Z$ contributes at most one point, giving the desired bound.

Take a finitely generated field $M/K$ defining $\A,X,D_X$. Every
$M$-conjugate of a torsion point $P\in X-D_X$ lies in
$X-D_X$ and has the same $B$-order $b$, since the action
is defined over $M$. By Lemma~\ref{period-coords},
these conjugates give distinct  $v$ satisfying
\[
H(v)\le q^{\deg b}=\#(BP)\le N(P).
\]
Combining Theorem~\ref{orbits} with \eqref{e:count}
applied at $H=N(P)$, we get
\[
    N(P)^{1/(4m)}\ll_{\A,M}[M(P):M]
    \ll_{\A,X,\varepsilon}N(P)^\varepsilon.
\]
Taking $\varepsilon<1/(4m)$ bounds $N(P)$ and hence $\deg b$.
There are only finitely many such monic $b$, and $\A[b]$ is finite for each.
\end{proof}

\begin{proof}[Proof of Theorem~\ref{mm}]
Following \cite[\S3]{pz}, we argue by induction on the ambient dimension, allowing the coefficient ring to vary. The assertion for a point is immediate, so we suppose $\dim X>0$.
By Lemma~\ref{off}, $X$ is the union of the closed set $D_X$ and
finitely many points, since this union contains the dense torsion
subset; by irreducibility we have  $X=D_X$. Moreover, by Lemma~\ref{l:6.1} a
positive dimensional $B$-submodule $H$ stabilizes $X$.

If $H=\A$, then $X=\A$ and we conclude. Otherwise we introduce the  quotient
$\beta\colon \A|_B\rightarrow \A'=\A|_B/H$. By \cite[Proposition~5.25(a)]{hj} this is
a (smooth) surjection of abelian $B$-modules and we have the short  exact sequence
\[
0\rightarrow M(\A')\rightarrow M(\A|_B)
\rightarrow M(H)\rightarrow 0 \ .
\]
Hence $\A'$ is pure of the same weight as $\A|_B$, see 
\cite[Proposition~3.11(c)]{hj}. 
By functoriality of the exponential, the diagram
\[
\begin{tikzcd}
\Lie\A \arrow[r, "\exp"] \arrow[d, "d\beta"']
    & \A(\C) \arrow[d, "\beta"] \\
\Lie\A' \arrow[r, "\exp_{\A'}"']
    & \A'(\C)
\end{tikzcd}
\]
commutes. Both $\exp$ and $\beta$ are surjective,
so is $\exp_{\A'}$, which means that $\A'$ is uniformizable.
In addition, $B$ acts by scalars on $\Lie\A'=\Lie\A/\Lie H$.

Since $X+H=X$, we have $\beta^{-1}(\beta(X))=X$. Thus the complement
of $\beta(X)$ is the open $\beta(\A- X)$. 
 By Lemma~\ref{period-coords} the closed irreducible variety $\beta(X)$ has dense
$B$-torsion.  By induction, $\beta(X)$ is a translate of a $B$-submodule
$J\subset\A'$, and choosing any torsion point $P\in X$, we get $\beta(X)=\beta(P)+J$.
Thus  $X=P+\beta^{-1}(J)$. The map $\beta^{-1}(J)\rightarrow J$ is
smooth and surjective with connected fibers, so $\beta^{-1}(J)$ is
reduced and connected.  It is therefore a $B$-submodule, hence a sub-$A_0$-module by the observation preceding Lemma~\ref{l:6.1}.
\end{proof}

\end{document}